\documentclass[11pt,reqno]{amsart}
\usepackage{amsmath,amssymb}
\usepackage[letterpaper,margin=1in]{geometry}
\newtheorem{theorem}{Theorem}[section]
\newtheorem{lemma}[theorem]{Lemma}
\newtheorem{proposition}[theorem]{Proposition}

\theoremstyle{remark}

\newcommand{\C}{\mathbb C}
\newcommand{\N}{\mathbb N}
\newcommand{\mm}{\mathfrak m}
\newcommand{\gr}{\operatorname{gr}}

\newcommand{\Bor}{\operatorname{Bor}}
\newcommand{\OO}{\mathcal O}
\newcommand{\Jinf}{J^{\omega}}
\newcommand{\xto}[1]{\xrightarrow{#1}}
\title{A counterexample to Jacobson's conjecture}
\author{Jason Fang}
\address{Department of Pure Mathematics,
University of Waterloo, Waterloo, ON, Canada}
\email{j7fang@uwaterloo.ca}

\author{Jason Bell}
\address{Department of Pure Mathematics,
University of Waterloo, Waterloo, ON, Canada}
\email{jpbell@uwaterloo.ca}
\keywords{Jacobson's conjecture, noetherian rings,
idealizers, Jacobson radical, difference operators,
Borel transform}

\subjclass[2020]{Primary 16N20, 16P40;
Secondary 16S36, 39A70}

\begin{document}
\begin{abstract}
We construct a left and right noetherian complex
algebra whose Jacobson radical has a nonzero
intersection of its powers, thereby disproving
Jacobson's conjecture. The construction and proof
were discovered by Claude Fable 5.2 using research
notes generated with the assistance of ChatGPT-6 Astra.
\end{abstract}

\maketitle

\section{Introduction}

Given a ring $R$ with Jacobson radical $J(R)$, we put
\[
    \Jinf(R)=\bigcap_{n\geq1}J(R)^n.
\]
It is an immediate consequence of the Krull
intersection theorem that $\Jinf(R)=0$ whenever $R$
is a commutative noetherian ring. In 1956, Jacobson
\cite[p.~200]{Jacobson} asked whether the same
conclusion holds for arbitrary right noetherian rings.

A beautiful construction of Small \cite{Small} from
1965 provided the key to answering this question.
Small, motivated by questions concerning the symmetry
of homological properties of noetherian rings,
considered upper triangular matrix rings of the form
\[
    \begin{pmatrix}
        D & \operatorname{Frac}(D)\\
        0 & \operatorname{Frac}(D)
    \end{pmatrix},
\]
where $D$ is a commutative noetherian domain.

In a paper appearing
immediately after Small's in an issue of the Proceedings of the National Academy of Sciences, Herstein \cite{Herstein}
observed that these rings give counterexamples to
Jacobson's original question whenever $J(D)\ne0$. Indeed,
since $J(D){\rm Frac}(D)={\rm Frac}(D)$, the strictly upper triangular ideal
is contained in every power of the Jacobson radical.
The difficulty with using these examples to obtain two-sided
noetherian counterexamples is that ${\rm Frac}(D)$ is not finitely generated
as a $D$-module when $J(D)\ne0$.

Herstein was thus led to ask whether $\Jinf(R)=0$
when $R$ is both left and right noetherian. Although Jacobson originally asked the question for right noetherian rings, 
the two-sided version of the question is now generally referred to as Jacobson's
conjecture. Jategaonkar \cite{JategaonkarPID} subsequently
constructed one-sided noetherian domains with nonzero intersection
of the powers of their Jacobson radicals. Important positive results were obtained
by Jategaonkar and Cauchon \cite{Jategaonkar,Cauchon}, who established
the conjecture for fully bounded noetherian rings,
and by Lenagan \cite{Lenagan}, who established it
for noetherian rings of Krull dimension one. Further results related to the conjecture were
obtained by Brown and Lenagan \cite{BrownLenagan},
Szczepa\'nski \cite{Szczepanski}, and Snider
\cite{Snider}. We also mention the work of Braun
and Hajarnavis \cite{BraunHajarnavis}, who showed
that the Jacobson radical of a prime noetherian
ring need not have the Artin--Rees property.

In this paper, we give a counterexample to
Jacobson's conjecture. The starting point for our work again lies in
Small's construction and ideas of Jategaonkar \cite{Jategaonkar81}. Given noetherian rings
$R$ and $R'$ and an $(R,R')$-bimodule $M$, the
triangular matrix ring
\[
    \Gamma=
    \begin{pmatrix}
        R & M\\
        0 & R'
    \end{pmatrix}
\]
is left and right noetherian provided that $M$ is
finitely generated on both sides. Thus, in order to
adapt Small's construction to the two-sided
noetherian setting, it suffices to construct such
rings and a bimodule $M$ for which 
\[
    \bigcap_{n\geq1}J(R)^nM
\neq (0).
\] This paper shows that this construction can be carried out.
\begin{theorem}\label{thm:main}
There exists a left and right noetherian complex
algebra whose Jacobson radical has nonzero
intersection of its powers.
\end{theorem}

Throughout, noetherian means left and right
noetherian, dimensions are taken over the ground
field, and all algebras over a field have the
field in their centre.

\section{Idealizers and the construction strategy}\label{sec:2}
The starting point for this construction is that it suffices to find
noetherian local $k$-algebras $R$ and $R'$ with radicals $I$ and $K$,
respectively, and residue field $k$, and an $(R,R')$-bimodule $M$,
finitely generated on both sides, such that
\[
 \bigcap_{n\geq1}I^nM\ne0.
\]
Indeed, the triangular matrix ring
$\Gamma=\left(\begin{smallmatrix}R&M\\0&R'\end{smallmatrix}\right)$
is then a counterexample.

The use of noetherian bimodules to study Jacobson's
conjecture was developed extensively by Jategaonkar
\cite{Jategaonkar81}, who in particular discussed
the construction of counterexamples via generalized
triangular matrix rings.

The approach used here to construct such a bimodule is
to make use of idealizer subrings of a ring of
difference operators. Somewhat surprisingly, the
construction relies on elementary properties of
the formal Borel transform.

We start with a noetherian local $k$-domain $T$ with residue field $k$
and take a right ideal $I$ and a left ideal $K$ of $T$, both contained
in its Jacobson radical. We put $R=k+I$, $R'=k+K$ and
$M=I\otimes_T K$. The left action of $R$ on $I$ and the right action
of $R'$ on $K$ make $M$ an $(R,R')$-bimodule. There are two problems one must now grapple with. The first is that one needs $R$ and $R'$ to be
noetherian, which does not generally hold when one passes to idealizer subrings of noetherian rings.  The second issue is that we need the bimodule $M$ to have the property that
the intersection of the $I^nM$ is nonzero. Thankfully, noetherianity of idealizers is well-studied and idealizer subrings have proved to be a useful
source of examples of noetherian rings with
unusual properties; see, for example, the work
of Rogalski \cite{Rogalski}, Sierra \cite{Sierra},
and Reynolds \cite{Reynolds}. For the application in this paper, we use the following versions of the criteria for noetherian idealizer subrings of Stafford
\cite[Lemma~1.2]{Stafford} and Rogalski
\cite[Propositions~2.1 and 2.2]{Rogalski}.

\begin{lemma}\label{lem:idealizer}
Let $T$ be a noetherian local $k$-domain with radical $\mm$ and residue
field $k$, let $I\subseteq\mm$ be a nonzero right ideal, and put
$R=k+I$ and $U=T/I$. Then $R$ is local with radical $I$. Moreover:
\begin{enumerate}
\item[(i)] $R$ is left noetherian if and only if
\begin{equation}\label{eq:tor}
 \dim_k (I\cap H)/IH<\infty
\end{equation}
for every left ideal $H$ of $T$.
\item[(ii)] If $R$ is right noetherian, then
\begin{equation}\label{eq:hom}
 \dim_k\operatorname{Hom}_T(T/I,T/G)<\infty
\end{equation}
for every right ideal $G$ of $T$. If $R$ is the full idealizer of $I$
in $T$, the converse holds, and for sufficiency it is enough to check
\eqref{eq:hom} for $G\supseteq I$.
\end{enumerate}
If $R$ is right noetherian, then $T$ is noetherian as a right $R$-module and the two-sided ideal $TI$ contains
a power of $\mm$.
\end{lemma}

\begin{proof}
For $i\in I$, the element $1+i$ is invertible in $T$ since
$I\subseteq\mm$, and $(1+i)^{-1}=1-i(1+i)^{-1}\in R$.
Every element of $R\setminus I$ has the form $c(1+c^{-1}i)$ with
$c\in k^\times$ and $i\in I$, and hence is a unit. As $R/I=k$,
this proves locality and $J(R)=I$.
The left noetherianity criterion now follows immediately from
the left-right dual of Rogalski's criterion \cite[Proposition~2.2]{Rogalski}, since
$R/I=k$.
The sufficiency assertion in (ii) for the full idealizer is the dual of
\cite[Lemma~1.2]{Stafford}; see also the proof of
\cite[Proposition~2.1]{Rogalski}.

If $R$ is right noetherian, left multiplication by a nonzero element
of $I$ embeds $T_R$ in $R_R$, so $T_R$ is noetherian. The space
$\operatorname{Hom}_T(U,T/G)$ identifies via evaluation at $1+I$ with
$\{v\in T/G:vI=0\}$, an $R$-submodule killed by $I$; this proves
\eqref{eq:hom}. Taking $G=TI$, for which every element of $T/G$ is annihilated on the
right by $I$, gives $\dim_k T/TI<\infty$.
The images of the descending radical powers in $T/TI$ stabilize, so Nakayama's lemma
implies $\mm^d\subseteq TI$ for some $d$.
\end{proof}

We note that the full idealizer
of $I$ is $\{a\in T:aI\subseteq I\}$, so it equals $k+I$ precisely when
$\{u\in U:uI=0\}=k(1+I)$.

The following sufficient conditions are convenient in our example.
\begin{lemma}\label{lem:fred-idealizer}
Let $T$ be a noetherian local $k$-domain with
Jacobson radical $\mm$ and residue field $k$.
Let $I$ be a nonzero right ideal contained in
$\mm$ and suppose that $R=k+I$ is the full
idealizer of $I$ in $T$. Put $U=T/I$ and
suppose that:
\begin{enumerate}
\item[(i)] every nonzero right $T$-submodule of $U$
has finite codimension over $k$;
\item[(ii)] for every nonzero $a\in T$, the $k$-linear
map $u\mapsto ua$ on $U$ has finite-dimensional
kernel and cokernel.
\end{enumerate}
Then $R$ is noetherian.
\end{lemma}
\begin{proof}
If $G\supsetneq I$ is a right ideal of $T$, then $T/G$ is
finite-dimensional by (i), so Equation \eqref{eq:hom} holds. For $G=I$, we have
$\operatorname{Hom}_T(U,U)\simeq k$ since $R$ is the full idealizer of $I$. Thus $R$ is right
noetherian by Lemma~\ref{lem:idealizer}.

For a nonzero left ideal $H$ of $T$, choose $0\ne h\in H$. Consider the map
\[
    \mu:U\otimes_T H\longrightarrow U,\qquad u\otimes a\mapsto ua.
\]
Its kernel is naturally isomorphic to $(I\cap H)/IH$, since
$U\otimes_T H\simeq H/IH$. Let $V$ be the image of $U\otimes_T Th$
in $U\otimes_T H$. The restriction of $\mu$ to $V$ has finite-dimensional
kernel, since the composite $U\simeq U\otimes_T Th\to V\to U$ is right
multiplication by $h$.

Since $T$ is a noetherian domain, it is an Ore domain (\cite[Theorem~2.1.15]{MR}), and $H/Th$ is a
finitely generated torsion left module. It is therefore a quotient of a
finite direct sum of modules $T/Tb$, with $b\ne0$. Since
$U\otimes_T(T/Tb)\simeq U/Ub$, the vector space $U\otimes_T(H/Th)$ is
finite-dimensional. By right exactness of tensor products, this space
is isomorphic to $(U\otimes_T H)/V$. Hence $\ker\mu$ is finite-dimensional.
Lemma \ref{lem:idealizer}(i) now gives left noetherianity.
\end{proof}

In the next sections we will produce a ring $T$ and left and right ideals
$K$ and $I$ of $T$ which can be used in the counterexample.

\section{The coefficient ring and difference operators}\label{sec:coefficient}
In this section we construct the coefficient ring
for the algebra that will ultimately be used in
the main counterexample. The proofs require a small
amount of complex analysis, although they can be
shortened considerably by appealing to difficult results
from functional analysis. The reader interested
primarily in the ring-theoretic aspects of the
construction may simply read the definition of
$B$ and take Lemmas~\ref{lem:coefficient}
and~\ref{lem:difference} as black boxes.

Let $\mathbb{D}$ be the open unit disc and let $\OO(\mathbb{D})\subseteq\C[[z]]$ denote the
$\mathbb{C}$-algebra of holomorphic functions on $\mathbb{D}$, identified with their Taylor
series at zero. We make use of the formal Borel transform
\[
    \Bor:t\C[[t]]\longrightarrow\C[[z]],\qquad
    \sum_{n\geq0}a_nt^{n+1}\mapsto\sum_{n\geq0}\frac{a_n}{n!}z^n,
\]
which is a vector space isomorphism. The key ring we will make use of is defined by
\begin{equation}
\label{eq:B}
    B:=\C\oplus\Bor^{-1}(\OO(\mathbb{D})).
\end{equation}
Stirling's formula shows that $B$ consists of power series $\sum b_n t^n$
with the property that
\[
    \limsup_{n\to\infty}\frac{|b_n|^{1/n}}{n}\leq 1/e.
\]
For $c\in\C$, let $\sigma_c$ denote the continuous $\mathbb{C}$-algebra automorphism of $\C[[t]]$
given by $\sigma_c(t)=t/(1-ct)$. We have $\sigma_c\sigma_d=\sigma_{c+d}$ and so this gives an embedding of $(\mathbb{C},+)$ in $\operatorname{Aut}_{\C}(\C[[t]])$.
We recall the following elementary Borel transform identities
(see Sauzin \cite{Sauzin}):
\begin{equation}\label{eq:borel}
    \Bor(fg)=\Bor(f)*\Bor(g),\qquad
    \Bor(\sigma_c(f))=e^{cz}\Bor(f)
\end{equation}
for $f,g\in t\C[[t]]$, where convolution is given on monomials by
\[
    z^i*z^j=\frac{i!j!}{(i+j+1)!}z^{i+j+1}.
\]
We also have $\Bor(f/t)=(\Bor(f))'$ for $f\in t^2\C[[t]]$ and
$\Bor(f(-t))(z)=-\Bor(f)(-z)$ for $f\in t\C[[t]]$.

For $0<r<1$, let
\[
    E_r=\left\{h=\sum_{n\geq0}h_nz^n:\
    \|h\|_r:=\sum_{n\geq0}|h_n|r^n<\infty\right\}.
\]
This is a complete normed algebra under ordinary multiplication, and
$\OO(\mathbb{D})=\bigcap_{0<r<1}E_r$. The inequality
$i!j!/(i+j+1)!\leq1/(j+1)$ gives the estimate
\begin{equation}\label{eq:convolution-estimate}
    \|v*h\|_r\leq\frac{r}{N+1}\|v\|_r\|h\|_r
    \qquad {\rm for}~v\in E_r,\ h\in z^NE_r.
\end{equation}

\begin{lemma}\label{lem:coefficient}
The set $B$ is a discrete valuation subring of $\C[[t]]$ with uniformizer
$t$, residue field $\C$, and completion $\C[[t]]$. The maps $\sigma_c$
and $f(t)\mapsto f(-t)$ restrict to continuous automorphisms of $B$.
\end{lemma}

\begin{proof}
By \eqref{eq:convolution-estimate}, convolution preserves $\OO(\mathbb{D})$;
thus \eqref{eq:borel} gives closure under multiplication. The Borel
identities also give stability under $\sigma_c$ and $f(t)\mapsto f(-t)$.
Since differentiation preserves $\OO(\mathbb{D})$, division by $t$ on series with
zero constant term preserves membership in $B$ (subtracting the
linear term first if necessary).

If $f\in B$ has zero constant term, put $h=\Bor(f)$ and write
\[
    h^{*n}:=\underbrace{h*h*\cdots*h}_{n}.
\]
Since $h^{*n}$ vanishes to order at least $n-1$, induction using
\eqref{eq:convolution-estimate} gives
\[
    \|h^{*n}\|_r\leq\frac{r^{n-1}\|h\|_r^n}{(n-1)!}.
\]
Hence $\sum_{n\geq1}h^{*n}$ converges in every $E_r$ and so defines an element of $\OO(\mathbb{D})$. As a formal series
it equals $\Bor((1-f)^{-1}-1)$, so $(1-f)^{-1}\in B$. Every nonzero
series in $B$ is therefore a power of $t$ times a unit. The remaining
assertions follow from $\C[t]\subseteq B$ and
$t^nB=B\cap t^n\C[[t]]$ for all $n$.
\end{proof}
We need one more reasonably technical lemma that will allow us to deduce that the idealizer rings that are ultimately constructed are noetherian.
\begin{lemma}\label{lem:difference}
Let $c_1,\ldots,c_s$ be distinct complex numbers and
let $b_1,\ldots,b_s$ be nonzero elements of $B$.
Then the $\C$-linear map
\[
    L=\sum_{j=1}^s b_j\sigma_{c_j}:B\longrightarrow B
\]
has finite-dimensional kernel and cokernel.
Moreover, if precisely one of the $b_j$ is a unit
and its corresponding $c_j$ is zero, then $L$
is bijective.
\end{lemma}

\begin{proof}
Multiplication by a power of $t$ is injective with finite-dimensional
cokernel, so for the finiteness assertion we may factor out a common
power of $t$ and assume that at least one $b_j$ is a unit.
Write $b_j=d_j+v_j$, with $d_j\in\C$ and $v_j\in tB$.
By \eqref{eq:borel}, the restriction of $L$ to $tB$ corresponds under
the map $\Bor$ to the operator $\Phi(h)=gh+U(h)$ on $\OO(\mathbb{D})$, where
\[
    g(z)=\sum_j d_je^{c_jz},\qquad
    U(h)=\sum_j\Bor(v_j)*(e^{c_jz}h).
\]
A Vandermonde determinant argument shows that $g\ne0$, since the
$c_j$ are distinct and not all the $d_j$ vanish.

By \eqref{eq:convolution-estimate}, and since multiplication by
$e^{cz}$ preserves $z^NE_r$, there is a constant $C_r$,
independent of $N$, such that
\[
    \|U(h)\|_r\leq\frac{C_r}{N+1}\|h\|_r
    \qquad {\rm for}~h\in z^NE_r.
\]
In particular, $U$ and $\Phi$ act on each $E_r$ by the same formulas.
Suppose that $g$ has no zeros on $|z|=r$ and has $q$ zeros inside
this circle, counted with multiplicity.
Write
\[
    g(z)=a(z)\prod_{i=1}^q(z-\alpha_i),
\]
where $|\alpha_i|<r$ and $a$ is holomorphic and nonvanishing on
a neighbourhood of the closed disc of radius $r$. Thus both $a$
and $1/a$ belong to $E_r$.
For $|\alpha|<r$, define $S_\alpha:E_r\to E_r$ by
\[
    S_\alpha(h)=\frac{h(z)-h(\alpha)}{z-\alpha}.
\]
Then $S_\alpha$ is a left inverse to multiplication
by $z-\alpha$ and has one-dimensional kernel.
Moreover, by considering its action on monomials
and summing a geometric series, we obtain
\[
    \|S_\alpha(h)\|_r
    \leq\frac{\|h\|_r}{r-|\alpha|}
    \qquad {\rm for}~h\in E_r.
\]
Consequently, the map
\[
    S(h)=(S_{\alpha_q}\circ\cdots\circ
    S_{\alpha_1})(h/a)
\]
is bounded and satisfies $S(gh)=h$. Since each $S_{\alpha_i}$
is surjective with one-dimensional kernel, we have
$\dim_\C\ker S=q$.

Let $P_N$ be the projection from $E_r$ onto $z^NE_r$
obtained by discarding terms of degree less than $N$.
Since $S(gh)=h$, we have
\[
    P_NS\Phi(h)=h+P_NSU(h)
    \qquad {\rm for}~h\in z^NE_r.
\]
Moreover, since $P_N$ has operator norm one and $S$ is bounded,
we have
\[
    \|P_NSU(h)\|_r
    \leq\frac{\|S\|C_r}{N+1}\|h\|_r
    \qquad {\rm for}~h\in z^NE_r,
\]
where $\|S\|$ denotes the operator norm of $S$
on $E_r$.

Thus, for sufficiently large $N$, the operator
$\Psi=P_NSU|_{z^NE_r}$ has norm less than one.
Since $z^NE_r$ is complete, the operator
\[
    P_NS\Phi|_{z^NE_r}=1+\Psi
\]
is invertible, with inverse given by the convergent
series $\sum_{j\geq0}(-1)^j\Psi^j$.

In particular, $\Phi$ is injective on $z^NE_r$ and
$P_NS$ maps $\Phi(z^NE_r)$ isomorphically onto $z^NE_r$.
It follows that
\[
    E_r=\Phi(z^NE_r)\oplus\ker(P_NS).
\]
Since $S$ is surjective with $q$-dimensional kernel
and $P_N$ has $N$-dimensional kernel, we have
\[
    \dim_\C\ker(P_NS)=N+q.
\]

Consider the induced linear map
\[
    E_r/z^NE_r\longrightarrow E_r/\Phi(z^NE_r),
    \qquad h+z^NE_r\mapsto\Phi(h)+\Phi(z^NE_r).
\]
Its kernel is naturally isomorphic to $\ker(\Phi|_{E_r})$,
since $\Phi$ is injective on $z^NE_r$, and its cokernel
is naturally isomorphic to $E_r/\Phi(E_r)$.
Since the domain has dimension $N$ and the codomain
has dimension $N+q$, the rank-nullity formula gives
\begin{equation}\label{eq:dimension-formula}
    \dim_\C E_r/\Phi(E_r)
    =q+\dim_\C\ker(\Phi|_{E_r}).
\end{equation}
In particular, both dimensions are finite.

Choose radii $r_n$ increasing to $1$ such that $g$
has no zeros on $|z|=r_n$. Since $g$ is entire and
nonzero, it has finitely many zeros in the closed
unit disc. Put
\[
    V_n=\ker(\Phi|_{E_{r_n}}).
\]
Since $E_{r_{n+1}}\subseteq E_{r_n}$, the $V_n$
form a descending chain of finite-dimensional
subspaces of $\C[[z]]$. Thus there exists $n_0$
such that $V_n=V_{n_0}$ for all $n\geq n_0$.

The spaces $Y_n=\OO(\mathbb{D})\cap\Phi(E_{r_n})$ also
form a descending chain, and $\OO(\mathbb{D})/Y_n$ embeds
in $E_{r_n}/\Phi(E_{r_n})$. By
\eqref{eq:dimension-formula}, since the number of zeros
of $g$ in the discs of radii $r_n$ is uniformly bounded
and $\dim_\C V_n\leq\dim_\C V_1$, the codimensions
of the $Y_n$ are uniformly bounded. Hence the $Y_n$
stabilize.

We claim that
\[
    \bigcap_n Y_n=\Phi(\OO(\mathbb{D})).
\]
One inclusion is immediate. For the other,
let $h\in\bigcap_n Y_n$ and choose
$f_m\in E_{r_m}$ with $\Phi(f_m)=h$ for every
$m\geq n_0$. Then
\[
    f_{n_0}-f_m\in V_{n_0}=V_m
    \subseteq E_{r_m}.
\]
Since $f_m\in E_{r_m}$, it follows that
$f_{n_0}\in E_{r_m}$ for every $m\geq n_0$.
Consequently,
\[
    f_{n_0}\in\bigcap_{m\geq n_0}E_{r_m}
    =\OO(\mathbb{D}),
\]
proving the claim.

Thus $\Phi$ has finite-dimensional cokernel on $\OO(\mathbb{D})$,
and its kernel is contained in the finite-dimensional
space $V_1$. Hence the restriction of $L$ to $tB$ has
finite-dimensional kernel and cokernel, and the same
holds for $L$ on $B$ since $B/tB$ is one-dimensional.

Under the additional hypothesis, $g$ is a nonzero
constant. Since $U$ strictly increases the order
of nonzero power series (or sends them to zero),
$\Phi$ is injective. Taking $q=0$ in
\eqref{eq:dimension-formula} shows that $\Phi$ is
surjective on each $E_{r_n}$, and hence, by the
preceding argument, on $\OO(\mathbb{D})$. Thus $L$ restricts
to a bijection on $tB$. As $L$ also induces an
invertible map on $B/tB$, it is bijective on $B$.
\end{proof}
\section{Construction of the key ring}\label{sec:operator}
We now take the ring $B$ constructed in Section~\ref{sec:coefficient}.
Let $H$ denote the subgroup of $\{\sigma_c:c\in\C\}$ generated by
$\sigma_1,\sigma_{\sqrt{2}},\sigma_{\sqrt{3}}$. Since $1,\sqrt{2},\sqrt{3}$
are linearly independent over $\mathbb Q$ and $c\mapsto\sigma_c$ is
injective, $H$ is free abelian of rank three.
For convenience, put
\begin{equation}\label{eq:tau}
    a_j=\sqrt{j},\qquad \tau_j=\sigma_{a_j}
    \qquad (j=1,2,3).
\end{equation}

We form the smash product
\[
    B\#\C[H],
\]
which can be regarded as an iterated skew Laurent
polynomial extension of $B$ with variables
$u_1^{\pm1},u_2^{\pm1},u_3^{\pm1}$ that commute
with one another and satisfy
\[
    bu_j=u_j\tau_j(b)
\]
for $b\in B$ and $j=1,2,3$.

We now let $x_j=tu_j$ for $j=1,2,3$, and let $A$
denote the subalgebra of $B\#\C[H]$ generated by
$B$ and $x_1,x_2,x_3$. By construction, we have
a decomposition
\begin{equation}
\label{eq:A}
    A=\bigoplus_{\nu\in\N^3}
        u^\nu t^{|\nu|}B,
\end{equation}
where $\N=\mathbb Z_{\geq0}$, $u^\nu=u_1^{\nu_1}u_2^{\nu_2}u_3^{\nu_3}$
and $|\nu|=\nu_1+\nu_2+\nu_3$.

Observe that for $b\in B$ we have
\[
    bx_j=x_j\tau_j(b).
\]
Moreover,
\[
    x_ix_j=tu_iu_j\tau_j(t),
    \qquad
    x_jx_i=tu_iu_j\tau_i(t),
\]
and hence
\[
    x_ix_j=x_jx_i\frac{1-a_it}{1-a_jt}.
\]
In particular, $t,x_1,x_2,x_3$ are normal
elements of $A$.  The ring $T$ that we will ultimately need to give the construction needed for Theorem \ref{thm:main} is a localization of this ring $A$.

We recall that a two-sided ideal $\mathfrak a$ of a
noetherian ring $C$ has the \emph{left Artin--Rees property}
if for every finitely generated left $C$-module $M$,
every submodule $N$ of $M$, and every $n\geq1$,
there exists $m\geq1$ such that
\[
    N\cap\mathfrak a^mM\subseteq\mathfrak a^nN.
\]
The right Artin--Rees property is defined analogously.

A left $C$-module $M$ is said to be \emph{$\mathfrak a$-adically separated} if $\bigcap_{n\geq1}\mathfrak a^nM=0$.
If $\mathfrak a\subseteq J(C)$ has the left Artin--Rees
property, then every finitely generated left $C$-module
$M$ is $\mathfrak a$-adically separated, since taking
\[
    N=\bigcap_{n\geq1}\mathfrak a^nM,
\]
the Artin--Rees property gives $N=\mathfrak a N$.
Since $N$ is finitely generated by noetherianity, we have $N=0$ by Nakayama's lemma.

We now let $\mathfrak n$ denote the ideal of $A$ generated
by $t,x_1,x_2,x_3$. Then $A/\mathfrak n=\C$.

\begin{lemma}\label{lem:operator}
The ring $A$ is a left and right noetherian domain,
and $A\setminus\mathfrak n$ is both a left and right Ore set.
Moreover, the localization
\[
    T=A_{\mathfrak n}
\]
has the following properties:
\begin{enumerate}
\item it is a noetherian local domain with Jacobson radical
$\mm=\mathfrak nT$;
\item it has residue field $\C$;
\item it has associated graded ring
   $\gr_{\mm}(T)\cong\C[Y,X_1,X_2,X_3]$;
   \item $\mm$ has the Artin--Rees property
on both sides, and every finitely generated left
or right $T$-module is separated in the
$\mm$-adic topology.
\end{enumerate}
\end{lemma}

\begin{proof}
The commutation relations above show that $A$ is
an iterated skew polynomial extension of $B$ of
automorphism type. In fact, conjugation by each
$x_j$ in the quotient division ring of
$B\#\C[H]$ preserves the subring generated by $B$
and $x_1,\ldots,x_{j-1}$, as does conjugation by $x_j^{-1}$.
The skew Hilbert basis theorem \cite[Theorem~1.2.9]{MR} gives that $A$
is left and right noetherian. It is a domain as a subring of the skew
Laurent domain $B\#\C[H]$.

Since the elements $t,x_1,x_2,x_3$ are normal,
and ordered products of the $x_j$ differ from the
corresponding elements $u^\nu t^{|\nu|}$ by units
of $B$, a product involving at least $p$ of the normal generators
has coefficient of $u^\nu$ divisible by $t^{\max\{p,|\nu|\}}$.
Conversely, $u^\nu t^{\max\{p,|\nu|\}}$ differs by a unit factor
from a product of $\max\{p,|\nu|\}$ normal generators. Thus we have
\[
    \mathfrak n^p=
    \bigoplus_{\nu\in\N^3}
    u^\nu t^{\max\{p,|\nu|\}}B
\]
for every $p\geq0$. In particular, the images of
the elements
\[
    u^\nu t^p,\qquad |\nu|\leq p,
\]
form a $\C$-basis for
$\mathfrak n^p/\mathfrak n^{p+1}$.
Since the unit factors in the commutation relations
are congruent to $1$ modulo $tB$, it follows that
\[
    \gr_{\mathfrak n}(A)
    \cong\C[Y,X_1,X_2,X_3],
\]
where $Y$ and $X_j$ are the images of $t$ and $x_j$,
respectively, in $\mathfrak n/\mathfrak n^2$.

We next observe that the Rees ring
\[
    \mathcal R=\bigoplus_{p\geq0}\mathfrak n^ps^p
    \subseteq A[s],
\]
where $s$ is central, is noetherian. Indeed,
put $q_0=t$ and $q_j=x_j$ for $1\leq j\leq3$.
Since the $q_i$ are normal and generate $\mathfrak n$, their products of
length $p$ generate $\mathfrak n^p$ as a right ideal. Hence
\[
    A[q_0s,\ldots,q_3s]=\bigoplus_{p\geq0}\mathfrak n^ps^p.
\]
Conjugation by $q_i$ and by $q_i^{-1}$ preserves $A$ and sends each
$q_j$ to a $B$-unit multiple of itself. Extending conjugation by fixing
the central variable $s$, we see that conjugation by $q_i$ restricts
to an automorphism of $A[q_0s,\ldots,q_{i-1}s]$.
Adjoining $q_is$ therefore gives a homomorphic image of a skew polynomial
extension of automorphism type. Hence $\mathcal R$ is noetherian, and
the graded module argument gives the Artin--Rees property for
$\mathfrak n$ on both sides (see \cite[\S4.2]{MR}).

We use this to show that $A\setminus\mathfrak n$
is a right Ore set. Let $b\in A\setminus\mathfrak n$
and $a\in A$. Put $\mathcal E=A/bA$ and let $\bar a$ denote
the image of $a$ in $\mathcal E$. Since $b$ is congruent to
a nonzero scalar modulo $\mathfrak n$, we have
$\mathcal E=\mathcal E\mathfrak n$, and hence
$\mathcal E=\mathcal E\mathfrak n^p$ for all $p\geq1$.

Applying the Artin--Rees property to the cyclic
submodule $\bar a A$ of $\mathcal E$ (and using
$\mathcal E=\mathcal E\mathfrak n^p$ for every $p$),
we obtain, for sufficiently large $p$,
\[
    \bar a A=\bar a A\cap\mathcal E\mathfrak n^p
    \subseteq\bar a\mathfrak n\subseteq\bar a A.
\]
Thus $\bar a A=\bar a\mathfrak n$.
In particular, there is some $h\in\mathfrak n$
such that $\bar a=\bar a h$, and so
\[
    a(1-h)\in bA.
\]
Since $1-h\notin\mathfrak n$, this gives the right
Ore condition. The left Ore condition follows by
a symmetric argument.

Consequently, the localization
$T=A_{\mathfrak n}$ exists and is a left and right
noetherian domain. The elements of
$A\setminus\mathfrak n$ are invertible modulo
$\mathfrak n^p$ for every $p\geq1$, since they are nonzero scalars
modulo the nilpotent ideal $\mathfrak n/\mathfrak n^p$ of $A/\mathfrak n^p$.
By the universal property of localization, we therefore have
\[
    T/\mathfrak n^pT\cong A/\mathfrak n^p.
\]
Every element of $T$ outside $\mathfrak nT$ is a fraction of two
elements of $A\setminus\mathfrak n$, and is therefore a unit, and so $T$ is local with Jacobson radical
$\mm=\mathfrak nT$ and residue field $\C$.
Moreover, $\mm^p=\mathfrak n^pT$ for every $p$,
and the assertion concerning the associated graded
ring follows.

Finally, the conjugation automorphisms of $A$ preserve $\mathfrak n$,
and hence $A\setminus\mathfrak n$, so they extend to automorphisms of $T$.
The same pairwise normalizing relations hold in $T$, and the Rees ring
argument above applies to $(T,\mm)$, giving Artin--Rees on both sides.
The Artin--Rees property and Nakayama's lemma imply that every finitely generated
left or right $T$-module is $\mm$-adically separated.
\end{proof}

\section{The idealizer subrings of $T$}\label{sec:idealizers}

We use the ring $T$ constructed in
Lemma~\ref{lem:operator} and now construct a right
ideal $I$ and a left ideal $K$ of $T$ in order to
apply the strategy outlined in \S\ref{sec:2}.
Let $\lambda_1,\lambda_2,\lambda_3$ be nonzero complex numbers to be specified later and put
\begin{equation}\label{eq:IK}
    I=\sum_{j=1}^3(x_j-t)T,\qquad
    K=\sum_{j=1}^3T(x_j-\lambda_jt).
\end{equation}
Thus $I$ and $K$ are both contained in $\mm$.

Recall the smash product $B\#\C[H]$ and the automorphisms $\tau_j$
from Section~\ref{sec:operator}. We give $B$ the structure of a right module over
the smash product $B\#\C[H]$ by letting elements
of $B$ act by multiplication and setting
\[
    f\cdot u_j=(1-a_jt)\tau_j(f).
\]
These actions are bijective, since $1-a_jt$ is a unit of $B$.
They commute, since
\[
    (1-a_jt)\tau_j(f)=t\tau_j(f/t)
\]
and hence they are simultaneously conjugate to the commuting
automorphisms $\tau_j$ on the fraction field of $B$. Moreover, they respect
the defining relations $bu_j=u_j\tau_j(b)$
of the smash product.

Restricting this action to $A$, and recalling
that $x_j=tu_j$, we have
\begin{equation}\label{eq:actions}
    f\cdot x_j=t\tau_j(f).
\end{equation}
Put $I_0=\sum_j(x_j-t)A$. The map
$a\mapsto 1\cdot a$ induces an isomorphism
$A/I_0\simeq B$ of right $A$-modules.
Indeed, $1$ is annihilated by each $x_j-t$,
and in a word in the $x_j$ we may replace its
leftmost $x_j$ by $t$ modulo $I_0$ and move
$t$ to the right. Induction shows that $A/I_0$
is generated by $1+I_0$ as a right $B$-module;
the assertion follows since $1\cdot b=b$ for
$b\in B$.

We will use Lemma~\ref{lem:difference} to extend
this action to $T$.

\begin{proposition}\label{prop:noeth}
The right $A$-module structure on $B$ extends to $T$, with $T/I\simeq B$.
The rings $R=\C+I$ and $R'=\C+K$ are noetherian local domains with
Jacobson radicals $I$ and $K$, respectively. Moreover, $R'\simeq R^{\rm op}$.
\end{proposition}

\begin{proof}
Using the decomposition of $A$ in \eqref{eq:A}, write
$a=\sum_\nu u^\nu w_\nu$, where $w_\nu\in t^{|\nu|}B$ and only finitely
many $w_\nu$ are nonzero. Put
\[
    c_\nu=\sum_j\nu_ja_j=\nu_1+\sqrt{2}\nu_2+\sqrt{3}\nu_3.
\]
By the definition of the action of the $u_j$ and the identity
$\sigma_c\sigma_d=\sigma_{c+d}$, we have
\[
    f\cdot u^\nu=t\sigma_{c_\nu}(f/t)
                 =(1-c_\nu t)\sigma_{c_\nu}(f).
\]
Thus the action of $a$ on $B$ is
\[
    f\cdot a=\sum_\nu w_\nu(1-c_\nu t)\sigma_{c_\nu}(f).
\]
The $c_\nu$ are distinct by the linear independence of $1,\sqrt2,\sqrt3$
over $\mathbb Q$. Every nonzero $a$ thus acts by an operator of the
form given in Lemma~\ref{lem:difference} (omitting zero coefficients). The coefficient of every nontrivial
translation lies in $tB$, and by the description of $\mathfrak n$
in the proof of Lemma~\ref{lem:operator}, the coefficient $w_0$ of the
identity translation is a unit if and only if $a\notin\mathfrak n$. By Lemma~\ref{lem:difference}, elements
of $A\setminus\mathfrak n$ act bijectively, so the action extends uniquely to $T$.
The map $T\to B$ given by $a\mapsto1\cdot a$ is surjective, and for
$a\in A$ and $b\in A\setminus\mathfrak n$ we have
\[
    1\cdot(ab^{-1})=0\quad\Longleftrightarrow\quad 1\cdot a=0
    \quad\Longleftrightarrow\quad a\in I_0.
\]
Thus the kernel is $I_0T=I$, giving $T/I\simeq B$ as right $T$-modules.
Since every nonzero element of $T$ is a product of a nonzero element
of $A$ and the inverse of an element of $A\setminus\mathfrak n$,
every nonzero element of $T$ acts with finite-dimensional kernel and cokernel. Moreover, any nonzero right
$T$-submodule of $B$ is a nonzero ideal of the discrete valuation ring $B$ and hence has
finite codimension. Finally, if $f\in B$ is annihilated by $I$, then
$f\cdot(x_1-t)=t(\tau_1(f)-f)=0$. A nonconstant series whose first
nonconstant term is $ct^n$ has $\tau_1(f)-f$ with leading term
$nct^{n+1}$, so $f$ must be constant. Conversely, constants are annihilated by $I$, since $1\cdot I=0$.
Thus $R$ is the full idealizer subring for the right ideal $I$,
and Lemma~\ref{lem:fred-idealizer} gives the assertion for $R$.

To deal with $K$, let $\epsilon(b(t))=b(-t)$ for $b\in B$. Then
$\epsilon\tau_j\epsilon^{-1}=\tau_j^{-1}$, so the assignments
$b\mapsto\epsilon(b)$, $u_j\mapsto u_j$ define an anti-automorphism
$\iota_0$ of the skew Laurent ring. Let $\chi$ be the automorphism
fixing $B$ and sending $u_j$ to $\lambda_j^{-1}u_j$.
In the skew Laurent ring over the fraction field of $B$, put
$\iota=\operatorname{Ad}_t\circ\chi\circ\iota_0$, where
$\operatorname{Ad}_t(a)=tat^{-1}$.
Then $\iota(b(t))=b(-t)$ and $\iota(u_j)=\lambda_j^{-1}tu_jt^{-1}$.
By anti-multiplicativity,
\[
    \iota(x_j)=\iota(tu_j)=\iota(u_j)\iota(t)
    =-\lambda_j^{-1}tu_j=-\lambda_j^{-1}x_j.
\]
Since $A$ is generated by $B$ and the $x_j$, we have $\iota(A)=A$.
Moreover, $\iota(\mathfrak n)=\mathfrak n$, so $\iota$ extends to an
anti-automorphism of $T$. Since $\iota(x_j-t)=-\lambda_j^{-1}(x_j-\lambda_jt)$, we have
$\iota(I)=K$. In particular $\iota(R)=R'$, giving all the remaining
assertions.
\end{proof}

We will use the following saturation identity. Since multiplication by
$t$ is injective on $T/I\simeq B$ and since $t$ is normal in $T$, we have
\begin{equation}\label{eq:saturation}
    I\cap t^nT=I\cap Tt^n=It^n\qquad {\rm for}~n\geq0.
\end{equation}
Indeed, $at^n\in I$ implies $(a+I)t^n=0$, hence $a\in I$.

\section{Relations among the generators of $K$}

Recall that $x_j=tu_j$ for $j=1,2,3$ and that
$K$ is the left ideal of $T$ generated by the elements
$x_j-\lambda_jt$. Working in the skew Laurent ring
over the fraction field of $B$, we put
\[
    \theta_j=u_j-\lambda_j
    \qquad {\rm for}~j=1,2,3
\]
and define
\begin{equation}\label{eq:ab}
    s_j=t\theta_j,\qquad
    \alpha_j=t^2\theta_jt^{-1},\qquad
    \beta_j=t^3\theta_jt^{-2}.
\end{equation}
Thus $s_j=x_j-\lambda_jt$ and
\[
    K=Ts_1+Ts_2+Ts_3.
\]
Moreover, $\alpha_j=ts_jt^{-1}$ and
$\beta_j=t^2s_jt^{-2}$, so $\alpha_j$ and $\beta_j$
also belong to $A$ by normality of $t$ in $A$.

Let
\begin{equation}\label{eq:Q}
    Q=\begin{pmatrix}
        \alpha_2&-\alpha_1&0\\
        \alpha_3&0&-\alpha_1\\
        0&\alpha_3&-\alpha_2
    \end{pmatrix}
\end{equation}
and put
\begin{equation}\label{eq:E}
    E=(\beta_3,-\beta_2,\beta_1).
\end{equation}
Throughout this section we regard elements of
$T^{\oplus3}$ as $1\times 3$ row vectors.

\begin{lemma}\label{lem:relations}
Adopt the notation above. Then the following hold:
\begin{enumerate}
\item The relations among the generators
$s_1,s_2,s_3$ of the left ideal $K$ (that is, the rows $(b_1,b_2,b_3)$
with $\sum_j b_js_j=0$) are generated as a left $T$-module by the
rows of $Q$.
\item If $v\in T^{\oplus3}$ satisfies $vQ=0$,
then $v=aE$ for some $a\in T$.
\end{enumerate}
In particular, we have
\[
    I\otimes_T K\simeq I^{\oplus3}/I^{\oplus3}Q.
\]
\end{lemma}

\begin{proof}
Put $s=(s_1,s_2,s_3)^{\mathsf T}$.
Since the $\theta_j$ commute, we have
\[
    \alpha_i s_j=\alpha_j s_i,\qquad
    \beta_i\alpha_j=\beta_j\alpha_i
\]
for all $i,j$. Thus $Qs=0$ and $EQ=0$.

Recall from Lemma~\ref{lem:operator} that
\[
    \gr_{\mm}(T)\cong\C[Y,X_1,X_2,X_3],
\]
where $Y$ and $X_j$ are the images of $t$ and $x_j$,
respectively, in $\mm/\mm^2$. Since
\[
    tx_jt^{-1}=x_j(1-a_jt)^{-1}
              \equiv x_j\pmod{\mm^2},
\]
conjugation by $t$ acts trivially on $\mm/\mm^2$.
Consequently, the images of $s_j,\alpha_j$ and
$\beta_j$ in $\mm/\mm^2$ are all equal to
\[
    W_j=X_j-\lambda_jY.
\]
Observe that
\[
    \C[Y,X_1,X_2,X_3]=\C[Y,W_1,W_2,W_3]
\]
is a polynomial ring in the indicated variables.

We first establish the corresponding assertions
over this polynomial ring. Put
\[
    \overline Q=\begin{pmatrix}
        W_2&-W_1&0\\
        W_3&0&-W_1\\
        0&W_3&-W_2
    \end{pmatrix}.
\]
The relations among $W_1,W_2,W_3$ are generated
by the rows of $\overline Q$. Indeed, suppose that
\[
    aW_1+bW_2+cW_3=0.
\]
Reducing modulo $W_1$ and using the relative
primality of $W_2$ and $W_3$, we see that there
is some $d$ such that
\[
    b\equiv dW_3,\qquad c\equiv-dW_2
    \pmod{W_1}.
\]
Subtracting $d$ times the third row of
$\overline Q$, we may assume that $b$ and $c$
are divisible by $W_1$, in which case the
relation is a linear combination of the first
two rows of $\overline Q$.

Similarly, the kernel of right multiplication
by $\overline Q$ is generated by
$(W_3,-W_2,W_1)$. Indeed, if
$(a,b,c)\overline Q=0$, the first coordinate
equation gives $aW_2+bW_3=0$, so
$a=dW_3$ and $b=-dW_2$ for some $d$.
The second coordinate equation then gives
$c=dW_1$.

We now lift these assertions to $T$. Put
$F=T^{\oplus3}$, regarded as a free left
$T$-module with its $\mm$-adic filtration.
By Lemma~\ref{lem:operator}, this filtration is separated, so for each nonzero $v\in F$
there is a unique integer $d\geq0$ such that
\[
    v\in\mm^dF\setminus\mm^{d+1}F.
\]
We call $d$ the order of $v$ and denote by
$\operatorname{in}(v)$ the image of $v$ in
$\mm^dF/\mm^{d+1}F$, which we regard as a row
of homogeneous polynomials of degree $d$ in
$\C[Y,W_1,W_2,W_3]$.

Suppose that $0\ne v\in F$ satisfies $vs=0$
and has order $d$. Since the image of $s_j$
in $\mm/\mm^2$ is $W_j$, we obtain
\[
    \operatorname{in}(v)
    (W_1,W_2,W_3)^{\mathsf T}=0.
\]
By the polynomial calculation above, we have
$d\geq1$ and
\[
    \operatorname{in}(v)=\bar a\,\overline Q
\]
for some homogeneous row $\bar a$ of degree
$d-1$. Choose a representative
$a\in\mm^{d-1}F$ of $\bar a$. Then
\[
    v-aQ\in\mm^{d+1}F
\]
and $(v-aQ)s=0$, since $Qs=0$.
Repeating this procedure raises the order of
the remaining relation at each step. Thus,
after finitely many steps for each fixed $n$,
we obtain
\[
    v\in FQ+\mm^nF.
\]

Likewise, if $0\ne v\in F$ satisfies $vQ=0$,
then
\[
    \operatorname{in}(v)\overline Q=0.
\]
By our second polynomial calculation,
$\operatorname{in}(v)$ is a homogeneous
multiple of $(W_3,-W_2,W_1)$. Lifting the
coefficient to $T$ and subtracting the
corresponding multiple of $E$ raises the order
and preserves the relation, since $EQ=0$.
Repeating this procedure gives
\[
    v\in TE+\mm^nF
\]
for every $n\geq1$.

For either left submodule $L=FQ$ or $L=TE$,
Lemma~\ref{lem:operator} gives separatedness
of the finitely generated left $T$-module
$F/L$. Since
\[
    \mm^n(F/L)=(\mm^nF+L)/L,
\]
we have
\[
    \bigcap_{n\geq1}(L+\mm^nF)=L.
\]
This establishes both assertions.

In particular, the first assertion gives a
presentation
\[
    T^{\oplus3}\xto{Q}T^{\oplus3}
    \xto{s}K\longrightarrow0,
\]
where both maps are given by right multiplication.
Tensoring this presentation with the right
$T$-module $I$ gives that
\[
    I^{\oplus3}\xto{Q}I^{\oplus3}
    \longrightarrow I\otimes_T K
    \longrightarrow0
\]
is exact,
and hence $I\otimes_T K\simeq
I^{\oplus3}/I^{\oplus3}Q$, as required.
\end{proof}

\section{Construction of the counterexample}

We now construct a nonzero element of $M=I\otimes_T K$ that belongs to
$I^nM$ for every $n$, where $I$ and $K$ are as in \eqref{eq:IK}.
The idea is to associate a tensor to a formal power series $G$ in such
a way that subtracting any Taylor polynomial of $G$ leaves the tensor
unchanged. We can then use the tail of the series to put the same tensor
in successively higher powers of $I$.

Recall from \eqref{eq:B} that $B$ consists of the series whose
nonconstant part has Borel transform holomorphic on the open unit disc.
We take
\[
    G=-\sum_{n\geq1}4^nn!t^{n+1},\qquad
    \Bor(G)=\frac{z}{z-1/4}.
\]
The pole at $1/4$ gives $G\notin B$. We choose the scalars $\lambda_j$
so that this pole disappears on taking each of the three differences.
Indeed, recall from \eqref{eq:tau} that $\tau_j$ sends $t$ to
$t/(1-a_jt)$, where $a_j=\sqrt j$. Putting $\lambda_j=e^{a_j/4}$ and
\[
    \Delta_j=\tau_j-\lambda_j\operatorname{id}
\]
(as a linear operator on $\C[[t]]$), we obtain by \eqref{eq:borel}
\[
    \Bor(\Delta_jG)=(e^{a_jz}-e^{a_j/4})\frac{z}{z-1/4}.
\]
The right-hand side is entire, so $\Delta_jG\in tB$ for each $j$.

\begin{proposition}\label{prop:obstruction} Let $I, K, M$ and $T$ be as above.
There is a nonzero element of $\bigcap_{n\geq1}I^nM$.
\end{proposition}

\begin{proof}
Recall from Lemma~\ref{lem:relations} how to represent a tensor in $M$.
The three generators $s_j=x_j-\lambda_jt$ of the left ideal $K$ give a map
\[
    I^{\oplus3}\longrightarrow M,\qquad
    (c_1,c_2,c_3)\longmapsto\sum_{j=1}^3c_j\otimes s_j.
\]
It is onto and its kernel is $I^{\oplus3}Q$, where the rows of $Q$
in \eqref{eq:Q} generate the relations among the $s_j$.

For any $r(t)\in t\C[[t]]$ with $\Delta_jr(t)\in tB$ for all $j$, put
\[
    p(r(t))=t^{-1}(\Delta_3r(t),-\Delta_2r(t),\Delta_1r(t))\in B^{\oplus3}.
\]
We regard $p(r(t))$ as a row in $T^{\oplus3}$ via $B\subseteq T$.
We claim that the row $p(r(t))Q$ has entries in $I$. To see this, recall
that $I$ is the kernel of the right $T$-module map
$\rho:T\to B$ given by $\rho(a)=1\cdot a$ (see Proposition~\ref{prop:noeth}).
The nonzero entries of $Q$ are signed copies of the $\alpha_j$, and
on $B$ we have
\[
    f\cdot\alpha_j=\Delta_j(tf),\qquad
    f\cdot\beta_j=t^{-1}\Delta_j(t^2f).
\]
Indeed, by \eqref{eq:ab} we have $\alpha_jt=ts_j$ and
$\beta_jt^2=t^2s_j$, while $f\cdot s_j=t\Delta_j(f)$ by
\eqref{eq:actions}. The identities follow since $t$ acts injectively
on $B$ by multiplication.

Thus the first entry of $\rho(p(r(t))Q)$, where $\rho$ is applied
coordinatewise, is
\[
    \Delta_2\Delta_3r(t)-\Delta_3\Delta_2r(t)=0.
\]
The other two entries vanish for the same reason, since the $\Delta_j$
commute. Let $\eta(r(t))$ denote the tensor represented by $p(r(t))Q$.
Note that $\eta$ is linear on the space of series $r(t)$ under consideration.

We next check exactly when $\eta(r(t))$ is zero. This happens precisely
when there is a row $v\in I^{\oplus3}$ with $(p(r(t))-v)Q=0$.
By Lemma~\ref{lem:relations}, the rows over $T$ killed by $Q$ are
the left multiples of $E=(\beta_3,-\beta_2,\beta_1)$ from \eqref{eq:E}.
Thus we need $p(r(t))-aE\in I^{\oplus3}$ for some $a\in T$.
Applying $\rho$ entry by entry, and using the formula for the action
of the $\beta_j$ on $B$, this is equivalent to
\[
    p(r(t))=p(t^2\rho(a)).
\]
Since $\tau_1$ preserves the leading term of every nonzero formal
power series and $\lambda_1\ne1$, the operator $\Delta_1$ is
injective on $\C[[t]]$. The third coordinate therefore shows that
$p$ is injective. As $\rho$ maps onto $B$, we have proved
\begin{equation}\label{eq:eta-kernel}
    \eta(r(t))=0\quad\Longleftrightarrow\quad r(t)\in t^2B.
\end{equation}

In particular $\eta(G)\ne0$. By Proposition~\ref{prop:noeth}, $R=\C+I$
is noetherian, so Lemma~\ref{lem:idealizer} gives an integer $d\geq1$
such that $\mm^d\subseteq TI$. Fix $n\geq1$ and let $P$ be the Taylor
polynomial of $G$ through degree $dn$.
Since $G$ starts in degree two, $P\in t^2B$. By linearity and
\eqref{eq:eta-kernel}, $\eta(G)=\eta(G-P)$. The series $G-P$ has
order at least $dn+1$, and none of the $\Delta_j$ lowers order.
Moreover, $\Delta_j(G-P)\in tB$, so $p(G-P)$ has entries in
$B\cap t^{dn}\C[[t]]=t^{dn}B$. It follows that $p(G-P)Q$ has
entries in
\[
    I\cap t^{dn}T=It^{dn}
       \subseteq I\mm^{dn}\subseteq I(TI)^n=I^{n+1}.
\]
Here the equality $I\cap t^{dn}T=It^{dn}$ is \eqref{eq:saturation};
it uses that $t$ is normal and acts injectively on $T/I$. The last
equality uses $IT=I$. A row with entries in $I^{n+1}$ represents a
tensor in $I^nM$, by the displayed map at the start of the proof.
This proves that $\eta(G)\in I^nM$ for every $n$, as required.
\end{proof}

\begin{proof}[Proof of Theorem~\ref{thm:main}]
We retain the notation of the preceding sections.
By Proposition~\ref{prop:noeth}, $R=\C+I$ and $R'=\C+K$
are noetherian local rings with Jacobson radicals $I$
and $K$, respectively.

Since $K$ is finitely generated as a left $T$-module,
$M=I\otimes_T K$ is a quotient of a finite direct sum
of copies of $I$ as a left $R$-module. As $R$ is left
noetherian, $I$ is finitely generated as a left
$R$-module, and hence so is $M$. A symmetric argument
shows that $M$ is finitely generated as a right
$R'$-module.

Consequently, the triangular matrix ring
\[
    \Gamma=\begin{pmatrix}R&M\\0&R'\end{pmatrix}
\]
is noetherian and has Jacobson radical
\[
    J(\Gamma)=\begin{pmatrix}I&M\\0&K\end{pmatrix}.
\]
Since the upper right entry of $J(\Gamma)^{n+1}$
contains $I^nM$ for every $n\geq1$, we have
\[
    \Jinf(\Gamma)\supseteq
    \begin{pmatrix}
        0 & \bigcap_{n\geq1}I^nM\\
        0 & 0
    \end{pmatrix}
    \ne (0),
\]
where the last inequality follows from
Proposition~\ref{prop:obstruction}.
\end{proof}

\section*{AI Declaration}
The counterexample presented in this paper arose from a lengthy AI-assisted investigation undertaken by the first author over a period of several months involving several different approaches to Jacobson's conjecture. The investigation initially involved the use of ChatGPT, resulting in a substantial collection of research notes. In the subsequent stages of the investigation, Claude was used to review this material and explore further approaches to the problem. After the first author had worked with Claude for approximately ten days, Claude found an ingenious construction and proof that form the basis of this paper. The proof was subsequently simplified with the assistance of both Claude and ChatGPT. 
The second author played no role in the discovery
of the construction or its proof, contributing
only to the exposition and to placing the result
in the context of the existing literature. The authors have no plans to publish this in a traditional journal, but the first author plans to continue investigations into related questions. The attribution of authorship reflects the fact that
current journal policies do not permit AI systems to be listed as authors.

\end{document}